\documentclass[11pt]{article}
\usepackage{amsmath,amssymb}
\usepackage{booktabs, tabularx, float}
\usepackage{authblk}
\usepackage{color}
\usepackage{mathrsfs}
\usepackage{mathptmx}
\usepackage{verbatim}
\usepackage{epsfig}
\usepackage{CJK}
\usepackage{bm}
\usepackage{amsfonts}
\usepackage{amsthm}
\input{epsf.sty}
\usepackage{epsfig}
\usepackage[scr=boondox]{mathalfa}
\usepackage{framed}

\usepackage[title]{appendix}

\def\<{\langle}
\def\>{\rangle}

\def\be{\begin{equation}}
\def\ee{\end{equation}}
\def\ba{\begin{array}}
\def\ea{\end{array}}

\newtheorem{theorem}{Theorem}[section]
\newtheorem{lemma}{Lemma}[section]
\newtheorem{proposition}{Proposition}[section]
\newtheorem{corollary}{Corollary}[section]
\theoremstyle{definition}
\newtheorem{remark}{Remark}[section]

\numberwithin{equation}{section}

\usepackage{amsmath}
\usepackage{amsthm}
\usepackage{amsfonts}
\usepackage{pifont}
\usepackage{color}
\usepackage{bbm}
\usepackage{CJK}
\usepackage{mathrsfs}
\usepackage{fancyhdr}
\usepackage{graphicx}
\usepackage{pdfsync}
\usepackage{psfrag}
\usepackage{time}
\usepackage{txfonts}
\usepackage{tikz-cd}

\usepackage{stmaryrd}
\usepackage{mathrsfs}
\usepackage{txfonts}
\usepackage{amsfonts}

\def\be{\begin{equation}}
\def\ee{\end{equation}}
\def\br{\begin{eqnarray}}
\def\er{\end{eqnarray}}

\title{Finite-Time Blow-Up with Bounded Vorticity for the Three-Dimensional Incompressible Euler Equations}

\author{ Cheng Yang\thanks{Division of Mathematical Sciences, Nanyang Technological University, 21 Nanyang Link, Singapore 637371; 
 e-mail: \tt{cheng.yang@ntu.edu.sg} }
\\
}

\date{\today}

\begin{document}

\maketitle

\begin{abstract}
We construct a finite-energy \(C^1\) solution of the incompressible
Euler equations on \(\mathbb R^3\) whose velocity gradient blows up
at a finite time \(T_*\) while its vorticity remains uniformly bounded.
The flow is axisymmetric without swirl. The initial velocity belongs
to \(B^{5/4}_{12,1}\), and the initial vorticity is continuous, compactly
supported and smooth away from the origin. We group disjoint vortex
rings by their initial aspect ratio. Within each group, the rings
amplify the strain at the origin as their radial and axial scales
become comparable. Although the vorticity vanishes
there throughout the evolution, the radial strain and
\(\|\nabla U(t)\|_{L^\infty}\) both grow like \((T_*-t)^{-1}\).
As \(t\uparrow T_*\), the vorticity converges uniformly to a continuous
limit and the velocity converges uniformly to a field that fails to
be Lipschitz at the origin.

For each prescribed \(3<p<\infty\), we vary the ring amplitudes and
group sizes to obtain finite-time breakdown in \(B^{1+3/p}_{p,1}\)
with bounded vorticity. This rules out extending the classical
Beale--Kato--Majda \(L^1_tL^\infty_x\) vorticity criterion to these
critical velocity spaces. We also prove that the frequency summation exponent
\(q=1\) in the critical Besov continuation criterion is sharp.
For a single modified example, the vorticity extends continuously to
\(T_*\) in \(\dot B^0_{\infty,q}\) for every \(1<q\le\infty\), while
\(\int_0^{T_*}\|\Omega(t)\|_{\dot B^0_{\infty,1}}\,dt=\infty\).
\end{abstract}

\tableofcontents

\section{Introduction}

We consider the unforced incompressible Euler equations on \(\mathbb R^3\),
\begin{equation}\label{axc:euler}
 \partial_t U+(U\cdot\nabla)U=-\nabla P,\qquad
 \nabla\cdot U=0,\qquad U|_{t=0}=U_0,
\end{equation}
and write \(\Omega=\nabla\times U\) for the vorticity.
Can a classical solution lose Lipschitz regularity at a positive time
even if its vorticity converges uniformly to a continuous limit?
We give an affirmative answer for finite-energy axisymmetric flows
without swirl. At the origin the vorticity vanishes throughout the
evolution, yet the strain generated there by the surrounding vortex
rings becomes unbounded.

The regularity of the initial velocity is essential to this question.
For solutions in \(H^s(\mathbb R^3)\), \(s>5/2\), the classical
Beale--Kato--Majda criterion \cite{axc:BKM} guarantees continuation
past a finite time \(T\) provided
\[
 \int_0^T\|\Omega(t)\|_{L^\infty}\,dt<\infty .
\]
At the critical regularity \(B^{1+3/p}_{p,1}\), \(1<p<\infty\),
the velocity still has a bounded continuous gradient, and the
Cauchy problem is locally well posed \cite{GLY2016}. The corresponding
continuation criterion of Chae \cite{axc:Chae04} uses the stronger
condition (see also \cite[Theorem~2.2(ii)]{axc:Chae})
\[
 \int_0^T\|\Omega(t)\|_{\dot B^0_{\infty,1}}\,dt<\infty .
\]
Abidi, Hmidi and Keraani \cite{axc:AHK} raised the open problem of whether the classical Beale--Kato--Majda criterion remains valid in critical Besov spaces.
We show that it fails for each \(3<p<\infty\). We also show that the
exponent \(1\) governing summation over frequencies in
\(\dot B^0_{\infty,1}\) is sharp.

\subsection*{Geometric motivation}

Khesin and the author \cite{KhesinYang2021} studied a product
of spheres that collapses in finite time under the binormal flow.
This example led them to ask whether the
Euler equations themselves admit finite-time singularities with the
same symmetry. See also \cite{Yang2021,DrivasElgindi2023}.
The author answered this question for \(C^1\) velocities in
\cite{axc:Yang} by constructing finite-energy solutions with
\(\mathbb S^{d-3}\times\mathbb S^1\) symmetry and no swirl that
break down in finite time in every dimension \(d\ge5\).

To see how this geometry leads to the present problem, consider the
action of \(O(m+1)\times O(\ell+1)\) on
\(\mathbb R^{m+1}\times\mathbb R^{\ell+1}\), where \(d=m+\ell+2\).
Its generic orbits are products \(a\mathbb S^m\times b\mathbb S^\ell\).
Adopting the convention \(\mathbb S^0=\{-1,1\}\), we may view
reflection symmetry as a degenerate spherical symmetry, since
\(O(1)\) acts on the line by \(z\mapsto\pm z\). For \((m,\ell)=(1,0)\), equivariance under \(O(2)\)
gives axisymmetry without swirl, while the second factor imposes
reflection symmetry across \(z=0\). Thus the radial velocity \(U^r\)
is even in \(z\), and both the axial velocity \(U^z\) and the
azimuthal vorticity \(\Omega^\theta\) are odd.

The reduction to the two radial variables gives the lake equations
in the first quadrant with depth \(h(a,b)=a^m b^\ell\).
Here \(a=r\) and \(b=|z|\), so \(h=r\). This observation allows us
to adapt the construction of \cite{axc:Yang} to three dimensions.

\subsection*{Related work on finite-time blow-up}

\paragraph{Axisymmetric flows without swirl.}
The fluid transports the relative vorticity \(\Omega^\theta/r\). This identity underlies the classical global regularity
theory for smooth, sufficiently decaying data \cite{UkhovskiiYudovich1968}.
At critical Besov regularity, Abidi, Hmidi and Keraani
\cite{axc:AHK} proved global well-posedness under the additional
Lorentz space assumption \(\Omega_0^\theta/r\in L^{3,1}\).
This condition follows from \(U_0\in B^{1+3/p}_{p,1}\) when \(p<3\).
For the datum of Theorem~\ref{axc:main} we show that
\(\Omega_0^\theta/r\in L^3\setminus L^{3,1}\).

Elgindi \cite{Elgindi2021} established finite-time blow-up on \(\mathbb R^3\)
for axisymmetric velocities without swirl in \(C^{1,\alpha}\) for
sufficiently small \(\alpha>0\). Elgindi, Ghoul and Masmoudi
\cite{ElgindiGhoulMasmoudi2021} proved stability of the self-similar solution and
obtained finite-energy examples. They showed, in particular,
that for each prescribed \(1\le p<\infty\) one can keep
\(\|\Omega(t)\|_{L^p}\) uniformly bounded while
\(\int_0^{T_*}\|\Omega(t)\|_\infty\,dt=\infty\).
In the present construction the vorticity remains bounded even in
\(L^\infty\), at the cost of losing every positive H\"older exponent
of the initial velocity gradient.

\paragraph{Positive lifespan at \(C^1\) regularity.}
Bourgain and Li \cite{axc:BL} proved strong ill-posedness in \(C^1\),
including axisymmetric examples without swirl for which the velocity
gradient is unbounded on every time interval starting at zero.
Bang and Cheskidov \cite{axc:BCa} obtained vorticity norm inflation
and instantaneous blow-up for bounded initial vorticity with
\(\Omega_0^\theta/r\in L^{3,q}\), \(q>1\). Here \(q\) is a Lorentz
index, distinct from the frequency exponent in
Proposition~\ref{axc:qsharp}.
In our examples the critical Besov regularity gives a positive
classical lifespan. The gradient is bounded on every \([0,T]\) with
\(T<T_*\) and becomes unbounded only as \(t\uparrow T_*\).

\paragraph{Smooth initial data.}
The numerical work of Luo and Hou \cite{LuoHou2014} identified a possible
boundary singularity for axisymmetric flow with swirl. Chen and Hou
\cite{ChenHouAnalysis,ChenHouNumerics} proved nearly self-similar blow-up for smooth
finite-energy data in an axially periodic cylinder by combining
analysis with rigorous numerical estimates. Recent preprints also report
finite-time blow-up from smooth data on $\mathbb R^3$ and
$\mathbb T^3$ \cite{OpenAI2026,AlpogeBuckmasterCoiculescu2026}.

\subsection*{Main Results}

In this paper, we construct a finite-energy solution of the three-dimensional
incompressible Euler equations whose velocity gradient blows up in
finite time while its vorticity converges uniformly to a continuous
limit. At the origin the vorticity vanishes throughout the evolution,
yet the strain generated there by the surrounding vortex rings
becomes unbounded.

\paragraph{Finite-time breakdown with bounded vorticity.}
In Theorem~\ref{axc:main} we construct a divergence-free,
axisymmetric initial velocity without swirl,
\[
 U_0\in B^{5/4}_{12,1}(\mathbb R^3)\cap L^2(\mathbb R^3).
\]
Its vorticity is continuous, compactly supported and smooth away
from the origin. 
The unique classical solution conserves kinetic energy and has
finite maximal lifespan \(0<T_*<\infty\). Writing
\(\Omega=\nabla\times U\) and denoting the radial velocity by \(U^r\),
we prove
\[
 \sup_{t<T_*}\|\Omega(t)\|_\infty<\infty,
 \qquad
 \partial_r U^r(t,0,0)\asymp\|\nabla U(t)\|_\infty
 \asymp (T_*-t)^{-1}
 \quad(t\uparrow T_*).
\]
Both \(U(t)\) and \(\Omega(t)\) converge uniformly as \(t\uparrow T_*\).
The limiting velocity \(U_*\) satisfies \(U_*^r(r,0)/r\to+\infty\)
as \(r\downarrow0\), so it fails to be Lipschitz at the origin.

\paragraph{A counterexample at critical Besov regularity.}
Corollary~\ref{axc:norms} rules out extending the classical
Beale--Kato--Majda \(L^1_tL^\infty_x\) vorticity criterion
\cite{axc:BKM} to the entire class
\(C([0,T_*);B^{5/4}_{12,1}(\mathbb R^3))\).
For our solution, \(\|U(t)\|_{B^{5/4}_{12,1}}\to\infty\) as
\(t\uparrow T_*\), while
\[
 \int_0^{T_*}\|\Omega(t)\|_{L^\infty}\,dt<\infty,
 \qquad
 \int_0^{T_*}\|\Omega(t)\|_{\dot B^0_{\infty,1}}\,dt=\infty .
\]
The classical theorem assumes Sobolev regularity beyond that of our
data, which lie outside \(H^s(\mathbb R^3)\) for every \(s>5/2\).
The critical Besov criterion \cite[Theorem~2.2(ii)]{axc:Chae}
uses the second integral, which diverges as required.
Varying the packet weights gives a counterexample to continuation
under \(L^1_tL^\infty_x\) vorticity control in \(B^{1+3/p}_{p,1}\)
for each prescribed \(3<p<\infty\).

\paragraph{Sharpness of the frequency summation exponent.}
Proposition~\ref{axc:qsharp} shows that the exponent \(q=1\) in
this criterion is sharp. We distribute the same total amplitude
over more packets in each block. The resulting solution still
breaks down in finite time and satisfies
\[
 \Omega\in C\bigl([0,T_*];\dot B^0_{\infty,q}(\mathbb R^3)\bigr)
 \quad\text{for every }1<q\le\infty,
 \qquad
 \Omega(T_*)\notin\dot B^0_{\infty,1}(\mathbb R^3).
\]
For this single solution the time integral of the
\(\dot B^0_{\infty,q}\) norm is finite for every \(q>1\) and
infinite for \(q=1\). Thus no larger frequency summation exponent
can replace \(q=1\) in the critical continuation criterion.

\paragraph{Organization of the paper.}
In Section \ref{sec:axis3d-lake}, we reduce the axisymmetric Euler equations to a two-dimensional system on the quadrant.
Section~\ref{axc:sec1} constructs the initial data and derive an upper bound on the lifespan.
Section~\ref{axc:sec2} establishes the uniform vorticity bound, the
two-sided rate of gradient blow-up and the limiting profiles, completing
the proof of Theorem~\ref{axc:main}. Section~\ref{axc:sec3} studies
the consequences for continuation in critical Besov spaces.


\medskip

\section{Axisymmetric Euler flow as a lake equation on the quadrant}
\label{sec:axis3d-lake}

Let \(U\) be a finite-energy classical solution of the incompressible
Euler equations on \(\mathbb R^3\), axisymmetric and without swirl.
Assume that \(U\) and \(DU\) are bounded on compact time intervals.
Write \(X=(x',z)\), \(r=|x'|\), and use the cylindrical frame
\(e_r,e_\theta,e_z\) with \(e_\theta=(-\sin\theta,\cos\theta,0)\).
Then
\[
 U=U^r(t,r,z)e_r+U^z(t,r,z)e_z,\qquad
 \nabla\times U=\Omega^\theta e_\theta,\qquad
 \Omega^\theta=\partial_z U^r-\partial_r U^z .
\]
Since \(U\cdot\nabla=U^r\partial_r+U^z\partial_z\) does not differentiate
the frame, the Euler equations for \(r>0\) become
\begin{equation}\label{eq:axis3d-cyl}
 \begin{aligned}
 (\partial_t+U^r\partial_r+U^z\partial_z)(U^r,U^z)
    &=-(\partial_r P,\partial_z P),\\
 \frac1r\partial_r(rU^r)+\partial_z U^z&=0 .
 \end{aligned}
\end{equation}

\paragraph{Reflection symmetry.}
Assume the initial azimuthal vorticity is odd in \(z\).
Let \(S\) be reflection in the plane \(z=0\). The field
\(S U_0(SX)\) is divergence-free and its azimuthal vorticity is
\(-\Omega^\theta_0(r,-z)=\Omega^\theta_0(r,z)\).
Its difference from \(U_0\) is harmonic and belongs to \(L^2\), hence
vanishes. Uniqueness of finite-energy classical solutions propagates
this reflection symmetry. Consequently,
\[
 U^r(t,r,-z)=U^r(t,r,z),\qquad
 U^z(t,r,-z)=-U^z(t,r,z).
\]
Oddness gives \(U^z(t,r,0)=0\). On the axis, \(U^r(t,0,z)=0\) by continuity.

\begin{remark}[Reflection symmetry as a degenerate spherical symmetry]
The framework of Euler flows with spherical product symmetry naturally
extends to include reflection symmetries. Let $m,\ell\in\mathbb N_0$
and $d=m+\ell+2$. We consider incompressible Euler flows on
\[
 \mathbb R^d=\mathbb R^{m+1}\times\mathbb R^{\ell+1}
\]
that are equivariant under the natural action of
$O(m+1)\times O(\ell+1)$. Writing $X=(X',X'')$ and setting
$a=|X'|$ and $b=|X''|$, the generic symmetry orbits are products
of spheres
\[
 a\mathbb S^m\times b\mathbb S^\ell,
\]
and the corresponding reduced lake equations have depth
$h(a,b)=a^mb^\ell$. Under the convention
$\mathbb S^0=\{-1,1\}$, reflection symmetry can be viewed as a
degenerate spherical symmetry, since $O(1)=\{-1,1\}$ acts on
$\mathbb R$ by the identity and reflection about the origin.

In particular, the case $(m,\ell)=(1,0)$ corresponds to
three-dimensional axisymmetric Euler flows without swirl and with
reflection symmetry across the horizontal plane $z=0$. In this case,
the generic symmetry orbits are
\[
 a\mathbb S^1\times b\mathbb S^0
 =
 \bigl\{(a\cos\theta,a\sin\theta,\sigma b)
 \mid \theta\in[0,2\pi),\ \sigma=\pm1\bigr\},
\]
and the equivariance of the velocity field yields
\[
 U^r(t,r,-z)=U^r(t,r,z),\qquad
 U^z(t,r,-z)=-U^z(t,r,z).
\]
The corresponding lake depth is $h(a,b)=a$. 

Thus, 
the three-dimensional settings arise as a special
case of the same spherical product symmetry framework. In particular,
the corresponding Biot--Savart formulas are obtained by interpreting
integration over each zero-dimensional sphere with respect to counting
measure, namely
\[
 \int_{\mathbb S^0}f(\sigma)\,dS(\sigma)
 =\sum_{\sigma=\pm1}f(\sigma).
\]
\end{remark}

\paragraph{The lake equations.}
Set \(Q=[0,\infty)^2\), \(Q^\circ=(0,\infty)^2\), and restrict to
\(a=r,\ b=z\ge0\). Write \(u=(u_a,u_b)=(U^r,U^z)|_Q\) and \(p=P|_Q\).
Multiplying the divergence equation in \eqref{eq:axis3d-cyl} by \(a\)
gives the lake equations with depth \(h(a,b)=a\),
\begin{equation}\label{eq:axis3d-lake}
 \begin{aligned}
 \partial_t u+(u\cdot\nabla)u&=-\nabla p &&\text{in }Q^\circ,\\
 \partial_a(a u_a)+\partial_b(a u_b)&=0 &&\text{in }Q^\circ,\\
 u_a(t,0,b)&=0,\qquad u_b(t,a,0)=0 .
 \end{aligned}
\end{equation}
The depth vanishes only on the rotation axis \(a=0\). The edge \(b=0\)
is the symmetry plane. The momentum equation is equivalently
\(\partial_t(au)+\operatorname{div}(au\otimes u)+a\nabla p=0\).

\paragraph{Vorticity and transport.}
With the orientation \(da\wedge db\), the lake vorticity and potential
vorticity are
\[
 \omega=\partial_a u_b-\partial_b u_a=-\Omega^\theta|_Q,\qquad
 q=\frac{\omega}{a}\quad\text{in }Q^\circ .
\]
Taking the planar curl gives
\(\partial_t\omega+\operatorname{div}(\omega u)=0\).
Since \(\operatorname{div}u=-u_a/a\), this yields $(\partial_t+u\cdot\nabla)\omega=\frac{u_a}{a}\omega,$ hence
\begin{equation}\label{eq:axis3d-transport}
 (\partial_t+u\cdot\nabla)\frac{\omega}{a}=0.
\end{equation}
For \(C^1\) velocity these identities hold distributionally.
Let \(\Phi_t\) be the planar flow. For \(y=(\alpha,\beta)\in Q^\circ\)
we have
\begin{equation}\label{axc:flow}
 \omega(t,\Phi_t y)\det D\Phi_t(y)=\omega_0(y),\qquad
 (\Phi_t y)_a\det D\Phi_t(y)=\alpha .
\end{equation}
The first identity follows from Kelvin's circulation theorem on material
loops and Green's theorem. The second follows from the Jacobian equation
and \(\operatorname{div}(au)=0\). Dividing gives
\(q(t,\Phi_t y)=q_0(y)\) even when \(q_0\) is unbounded
near the corner.

\paragraph{Reconstruction and compatibility at the edges.}
The stream function \(\Psi(t,a,b)=\int_0^a s u_b(t,s,b)\,ds\) satisfies
\begin{equation}\label{eq:axis3d-psi}
 a u=(-\partial_b\Psi,\partial_a\Psi),\qquad
 \operatorname{div}\!\left(\frac1a\nabla\Psi\right)=\omega,\qquad
 \Psi|_{\partial Q}=0 .
\end{equation}
Indeed, \(\partial_b\Psi=-\int_0^a\partial_s(su_a)\,ds=-a u_a\).
Writing \(\Psi=a^2\phi\) also gives
\[
 \left(\partial_{aa}+\frac3a\partial_a+\partial_{bb}\right)\phi=q.
\]
This is the radial form of the five-dimensional Poisson equation, with
\(a\) the radius in \(\mathbb R^4\) and odd reflection in \(b\).

Conversely, a \(C^1\) solution of \eqref{eq:axis3d-lake} lifts to
\[
 U(t,x',z)=
 \left(u_a(t,r,|z|)\frac{x'}r,\ 
       \operatorname{sgn}(z)u_b(t,r,|z|)\right),\quad
 P(t,x',z)=p(t,r,|z|),
\]
with the first component set to zero at \(r=0\). In addition to tangency,
the exact compatibility conditions for a \(C^1\) lift are
\[
 \partial_a u_b(t,0,b)=0,\qquad \partial_b u_a(t,a,0)=0 .
\]
Equivalently, \(\omega=0\) on both edges. Indeed, tangential derivatives
of the vanishing normal components are zero. At \(r=0\) the radial
derivative and the quotient \(u_a/r\) both tend to \(\partial_a u_a(t,0,b)\).
The remaining conditions ensure differentiability of the even extensions.
The normal derivatives of \(p\) vanish by the momentum equation, so
Euler holds across both edges by continuity. Integration in \(\theta\)
and reflection in \(z\) give
\[
 \frac12\int_{\mathbb R^3}|U|^2\,dX
 =2\pi\int_Q a|u|^2\,da\,db .
\]

\paragraph{The reflected Biot--Savart law.}
For compactly supported continuous vorticity set \(x=(a,b)\),
\(y=(\alpha,\beta)\), and
\(D_\sigma=a^2+\alpha^2-2a\alpha\cos\theta+(b-\sigma\beta)^2\).
At \(X=(a,0,b)\), the source point
\(Y=(\alpha\cos\theta,\alpha\sin\theta,\sigma\beta)\) has vorticity
\(-\sigma\omega(y)e_\theta\). Substitution in the three-dimensional
Biot--Savart law with numerator \((\nabla\times U)(Y)\times(X-Y)\) gives
\begin{equation}\label{eq:axis3d-kernel}
 \begin{aligned}
 u(x)&=\int_Q K(x,y)\omega(y)\,dy,\\
 K(x,y)&=\frac{\alpha}{2\pi}\int_0^\pi
 \sum_{\sigma=\pm1}\frac{\sigma}{D_\sigma^{3/2}}
 \begin{pmatrix}(\sigma\beta-b)\cos\theta\\ a\cos\theta-\alpha\end{pmatrix}
 \,d\theta .
 \end{aligned}
\end{equation}
The numerator vector has length at most \(D_\sigma^{1/2}\).
Writing \(d_\sigma^\pm=((a\pm\alpha)^2+(b-\sigma\beta)^2)^{1/2}\)
and using \(\int_0^\pi D_\sigma^{-1}\,d\theta=\pi/(d_\sigma^+d_\sigma^-)\),
we obtain
\begin{equation}\label{axc:Kbound}
 |K(x,y)|\le\frac{\alpha}{2}\sum_{\sigma=\pm1}
 (d_\sigma^+d_\sigma^-)^{-1}\le |x-y|^{-1}.
\end{equation}
On \(b=0\), set \(D=a^2+|y|^2-2a\alpha\cos\theta\).
Integration by parts gives
\begin{equation}\label{axc:edge}
 \frac{K_a((a,0),y)}a
 =\frac{3\alpha^2\beta}{\pi}
 \int_0^\pi\frac{\sin^2\theta}{D^{5/2}}\,d\theta
 \ \longrightarrow\ F(y):=\frac{3\alpha^2\beta}{2|y|^5}
 \quad(a\downarrow0).
\end{equation}
For \(\omega\ge0\) this gives the exact strain formula
\[
 \lambda(t):=\partial_a u_a(t,0,0)=\int_Q F(y)\omega(t,y)\,dy .
\]
Indeed, Fatou's lemma first bounds the integral by \(\lambda(t)<\infty\).
On \(|y|>2a\) the quotient \(K_a/a\) is bounded by \(32F(y)\), so
dominated convergence applies. For \(|y|\le2a\), the angular formula gives
\[
 |K_a((a,0),y)|\le\frac{\alpha}{\pi}\int_0^\pi\frac{d\theta}{D}
 =\frac{\alpha}{|(a,0)-y|\,|(a,0)+y|}\le\frac1{|(a,0)-y|}.
\]
Thus the near contribution to \(u_a(t,a,0)/a\) is at most
\(6\pi\sup_{|y|\le2a}|\omega(t,y)|=o(1)\), with no bound on \(q\).
Finally, the off-diagonal derivatives vanish at the corner, and
\(\partial_a u_a+u_a/a+\partial_b u_b=0\) yields
\[
u(t,a,b)=\lambda(t)(a,-2b)+o\!\left(\sqrt{a^2+b^2}\right).
\]

\section{Finite-time breakdown of $C^1$ axisymmetric Euler flows}
\label{axc:sec1}

We consider the unforced incompressible Euler equations
\begin{equation}\label{axc:euler}
 \partial_t U+(U\cdot\nabla)U=-\nabla P,\qquad
 \operatorname{div}U=0,\qquad U|_{t=0}=U_0
 \quad\text{on }\mathbb R^3 .
\end{equation}
Write \(X=(x_1,x_2,z)\), \(r=(x_1^2+x_2^2)^{1/2}\) and
\(\Omega=\nabla\times U\). A classical solution on \([0,T)\) has
$$
U\in C^1([0,T)\times\mathbb R^3)\cap C([0,T);L^2),$$
continuous pressure
gradient, and bounded \(U,DU\) on every closed time slab ending before
\(T\). Uniqueness refers to the velocity. We use the matrix operator norm
for \(DU\) and inhomogeneous Besov spaces unless specified otherwise.

\begin{theorem}[Finite-time breakdown of \(C^1\) axisymmetric Euler flows]
\label{axc:main}
There exists a divergence-free, axisymmetric, swirl-free velocity
\[
 U_0\in B^{5/4}_{12,1}(\mathbb R^3)\cap L^2(\mathbb R^3)
          \subset C_b^1(\mathbb R^3)
\]
whose vorticity belongs to
\(C_c(\mathbb R^3)\cap C^\infty(\mathbb R^3\setminus\{0\})\).
Its azimuthal component is odd in \(z\) and nonpositive for \(z>0\).

The unique local classical solution of \eqref{axc:euler} has maximal
lifespan \(0<T_*<1\). It conserves kinetic energy and satisfies
\begin{equation}\label{axc:separation}
 \displaystyle
 \sup_{0\le t<T_*}\|\Omega(t)\|_\infty<\infty,\qquad
 \int_0^{T_*}\|DU(t)\|_\infty\,dt=\infty .
\end{equation}
More precisely, with \(U^r\) the radial velocity and the radial derivative
taken from \(r>0\),
\begin{equation}\label{axc:rate}
 \partial_r U^r(t,0,0)\asymp\|DU(t)\|_\infty
 \asymp (T_*-t)^{-1}\qquad (t\uparrow T_*).
\end{equation}
The vorticity converges uniformly to a continuous, compactly supported
field \(\Omega_*\). Its Biot--Savart velocity \(U_*\) is the uniform limit
of \(U(t)\) and satisfies
\begin{equation}\label{axc:trace}
 \lim_{r\downarrow0}\frac{U_*^r(r,0)}{r}=+\infty .
\end{equation}
\end{theorem}

\paragraph{A counterexample at critical Besov regularity.}
Theorem~\ref{axc:main} rules out extending the classical
Beale--Kato--Majda \(L^1_tL^\infty_x\) vorticity criterion to the
entire critical velocity class \(B^{5/4}_{12,1}(\mathbb R^3)\).
This Besov norm diverges even as the vorticity converges uniformly
(Corollary~\ref{axc:norms}).

\paragraph{Idea of the proof.}
The vorticity is supported on disjoint pairs of rings. At any point
only one pair can contribute to the vorticity, whereas all pairs
contribute with the same sign to the radial strain at the origin.
Grouping many small-amplitude rings of the same aspect ratio produces a large
combined strain while keeping each ring's deformation under control.
The arrangement adapts the block construction for two radial factors
in \cite{axc:Yang} to a radial variable and a reflection variable.

We obtain a positive lifespan from critical Besov regularity. We then derive quantitative estimates on the deformation of individual vortex rings in terms of the accumulated strain and use them to establish an upper bound on the lifespan. Throughout the proof, we use the time integral of the velocity gradient as the continuation quantity.
Section~\ref{axc:sec2} establishes the uniform vorticity bound, the blow-up rate and the limiting profiles. Section~\ref{axc:sec3} explains the role of the regularity hypothesis in the Beale--Kato--Majda criterion.

\subsection*{Besov spaces and critical regularity}

We recall the notation used below, following \cite[Section~2]{axc:AHK}.
Let \(\chi\) be a smooth radial cutoff equal to one on the unit ball
and supported in the ball of radius two. Set
\(\varphi(\xi)=\chi(\xi/2)-\chi(\xi)\), and let \(S_0\) and \(\Delta_j\)
be the Fourier multipliers with symbols \(\chi(\xi)\) and
\(\varphi(2^{-j}\xi)\), respectively. Thus
\(f=S_0f+\sum_{j\ge0}\Delta_jf\) in \(\mathcal S'(\mathbb R^3)\).
For \(s\in\mathbb R\) and \(1\le p,q\le\infty\), write
\(b_j=2^{js}\|\Delta_jf\|_{L^p}\). We use the norms
\[
 \|f\|_{B^s_{p,q}}=\|S_0f\|_{L^p}+\|(b_j)_{j\ge0}\|_{\ell^q},
 \qquad
 \|f\|_{\dot B^s_{p,q}}=\|(b_j)_{j\in\mathbb Z}\|_{\ell^q}.
\]
The homogeneous norm is understood modulo polynomials. The index \(p\)
measures spatial integrability within each frequency band, while \(q\)
governs summation over bands. The index \(j\) is independent of the
grouping of vortex rings into blocks in the construction below.

\paragraph{The critical indices.}
Under the Euler scaling \(U_\lambda(t,X)=\lambda^{-1}U(t,\lambda X)\),
the vorticity scales as \(\Omega_\lambda(t,X)=\Omega(t,\lambda X)\).
For dyadic \(\lambda\), reindexing the homogeneous norms gives
\[
 \|U_\lambda\|_{\dot B^s_{p,q}}
 =\lambda^{s-1-3/p}\|U\|_{\dot B^s_{p,q}},\qquad
 \|\Omega_\lambda\|_{\dot B^\sigma_{p,q}}
 =\lambda^{\sigma-3/p}\|\Omega\|_{\dot B^\sigma_{p,q}} .
\]
This singles out \(s=1+3/p\) and \(\sigma=3/p\). Bernstein's inequality
gives \(\|D\Delta_j U\|_\infty\lesssim
2^{j(1+3/p)}\|\Delta_j U\|_p\). At the critical index the choice \(q=1\)
ensures uniform convergence of the differentiated series. Hence
\[
 B^{1+3/p}_{p,1}\hookrightarrow C_b^1,\qquad
 B^{3/p}_{p,1}\hookrightarrow B^0_{\infty,1}\hookrightarrow C_b .
\]

\paragraph{Estimates for the construction.}
For \(0<\sigma<1\) and \(1<p<\infty\), cancellation of the dyadic
kernel gives \(\|\Delta_j f\|_p\lesssim
\min\{\|f\|_p,2^{-j}\|\nabla f\|_p\}\).
For \(f\ne0\), splitting the sum at
\(2^j\simeq\|f\|_{W^{1,p}}/\|f\|_p\) yields
\[
 \|f\|_{B^\sigma_{p,1}}
 \lesssim\|f\|_p^{1-\sigma}\|f\|_{W^{1,p}}^\sigma .
\]
We apply this estimate with \(p=12\) and \(\sigma=1/4\) to each
vorticity packet. For a divergence-free velocity of finite energy,
localization of the Biot--Savart law to an annulus gives
\[
 \|\Delta_j U\|_{12}\lesssim 2^{-j}\|\Delta_j\Omega\|_{12},
 \qquad
 \|\Delta_j DU\|_\infty\lesssim\|\Delta_j\Omega\|_\infty .
\]
By Bernstein's inequality, \(\|S_0U\|_{12}\lesssim\|U\|_2\).
Summing the two estimates with the appropriate weights gives
\[
 \|U\|_{B^{5/4}_{12,1}}\lesssim\|U\|_2+\|\Omega\|_{B^{1/4}_{12,1}},
 \qquad
 \|DU\|_\infty\lesssim
 \sum_{j\in\mathbb Z}\|\Delta_j\Omega\|_\infty
 =\|\Omega\|_{\dot B^0_{\infty,1}}.
\]
Finite energy fixes the representative in the second estimate.
The first bound allows us to apply the local existence theorem
of \cite{GLY2016} once we have summed the initial packets. The second
explains the vorticity norm in the critical continuation criterion
\cite[Theorem~2.2(ii)]{axc:Chae}. Although
\(\|\Delta_j\Omega\|_\infty\lesssim\|\Omega\|_\infty\) uniformly in
\(j\), this termwise bound gives no control of the sum.

\subsection{A uniform Taylor estimate and the choice of scales}

\begin{lemma}\label{axc:taylor}
If \(0\le w(y)\le \ell\alpha\) and \(M=\int_Qw\,dy<\infty\), then
\begin{equation}\label{axc:T}
 |\mathcal Kw(x)-J(w)Lx|\le C_T\ell |x|^2,\qquad
 J(w)\le C_J\ell^{2/3}M^{1/3}
\end{equation}
with absolute constants \(C_T,C_J\).
\end{lemma}

\begin{proof}
The strain is at most \(C(\ell s+M/s^2)\), by splitting the integral
at \(|y|=s\). Optimize in \(s\), treating the zero datum separately.
Put \(r_0=|x|>0\). For \(|y|>2r_0\), the homogeneity of \(K\) and
\(D_\sigma\ge(|y|-|\xi|)^2\) in the signed coordinates at \(\xi\) give
\(\sup_{|\xi|\le r_0}|D_x^3K(\xi,y)|\le C|y|^{-4}\).
Oddness eliminates the constant and quadratic terms. Hence
\[
 \int_{|y|>2r_0}|K(x,y)-F(y)Lx|w(y)\,dy
 \le C\ell r_0^3\int_{2r_0}^\infty s^{-2}\,ds
 \le C\ell r_0^2.
\]
On \(|y|\le2r_0\), \eqref{axc:Kbound} bounds the velocity contribution
by \(2\ell r_0\int_{|x-y|\le3r_0}|x-y|^{-1}dy\le C\ell r_0^2\).
The linear term there is at most
\(C\ell r_0\int_0^{2r_0}ds\). The assertion at \(x=0\) follows directly.
\end{proof}

\paragraph{The strain of a continuous distribution.}
For nonnegative compactly supported continuous \(\omega\) with
\(\omega(0)=0\) and \(C^1\) velocity, \eqref{axc:edge} and Fatou give
\(J(\omega)\le\partial_a u_a(0,0)<\infty\).
On \(|y|>2a\) the quotient in \eqref{axc:edge} is bounded by \(32F(y)\).
On \(|y|\le2a\) the contribution to \(u_a(a,0)/a\) is bounded by
\(6\pi\sup_{|y|\le2a}\omega(y)\) by \eqref{axc:Kbound}.
Dominated convergence on the former region proves
\begin{equation}\label{axc:strain}
 \lambda(t):=\partial_a u_a(t,0,0)=J(\omega(t)),\qquad
 DU(t,0)=\lambda(t)\operatorname{diag}(1,1,-2).
\end{equation}
The matrix identity follows from symmetry and incompressibility.

\paragraph{Blocks of packets.}
Fix \(0\le f\in C_c^\infty((1,2)^2)\) of integral one and let
\(C_f=\|f(v,w)/v\|_\infty\).
For constants \(A,B\ge1\) specified below and integers \(n\ge0\), set
\begin{equation}\label{axc:sizes}
 \varepsilon_n=e^{-3n},\quad
 N_n=\lceil BAe^{11n/2}\rceil,\quad
 \delta_n=\frac{Ae^{-n/2}}{N_n},\quad
 \frac{e^{-6n}}{2B}\le\delta_n\le\frac{e^{-6n}}B .
\end{equation}
Write \(k_n=\sum_{j<n}N_j\) and
\(I_n=\{k_n+1,\ldots,k_n+N_n\}\).
For \(i\in I_n\) define
\begin{equation}\label{axc:packets}
 \omega_{i,0}(a,b)=\delta_n f\left(\frac{a}{R_i\varepsilon_n},\frac b{R_i}\right),
 \qquad \omega_0=\sum_i\omega_{i,0}.
\end{equation}
Under the linear strain \(Lx\) the ratio \(a/b\) is multiplied by
\(e^{3s}\) after accumulated strain \(s\). Thus an entire block reaches
comparable coordinates at \(s=n\), independently of \(R_i\). The two
scales then equal \(R_i e^{-2n}\) up to fixed factors. Since \(F\) has
degree \(-2\), the gain over the initial amplitude will be
\(e^{4n}\varepsilon_n=e^n\). This explains the choice
\(N_n\delta_n=Ae^{-n/2}\), which is summable before multiplication by
the gain and grows exponentially afterwards.

\subsection{Fixing the parameters and the initial velocity}
\label{axc:initialdata}

For \(i\in I_n\), a change of variables gives
\begin{equation}\label{axc:ML}
 M_i=\int_Q\omega_{i,0}=\delta_nR_i^2\varepsilon_n,\qquad
 L_i=\|\omega_{i,0}/a\|_\infty
     =\frac{C_f\delta_n}{R_i\varepsilon_n}.
\end{equation}
By \eqref{axc:flow} these are the conserved mass and potential vorticity
bound for a transported packet. Thus its strain is at most
\(C_JL_i^{2/3}M_i^{1/3}=C_0\delta_n e^n\), where \(C_0=C_J C_f^{2/3}\).
Set
\[
 \mathcal R=[3/4,9e/4]\times[3e^{-2}/4,9/4],\qquad
 c_*=\min_{\mathcal R}F>0,\qquad C_U=\frac{C_0}{1-e^{-1/2}}.
\]
Choose \(A\ge1\) so that \(T_d=[c_*A(1-e^{-1/2})]^{-1}<1\), then set
\begin{equation}\label{axc:constants}
 S=2+\frac{C_Ue^{-1/2}}{c_*(1-e^{-1/2})},\qquad
 K_0=10e^S,\qquad \eta_n=\tfrac14 e^{-3n-2S}.
\end{equation}
The constant \(S\) will bound how far the accumulated strain of a packet
can exceed its target \(n\). With \(C_K=1+2\pi(K_0+1)C_f\), take
\(B\ge\max\{1,16C_K e^{2S}\}\). This fixes all block sizes and gives
\(2C_K\delta_n\le\eta_n/2\).
Finally choose the radii \(R_i>0\) recursively, with \(i\in I_n\), so that
\begin{equation}\label{axc:radii}
 R_i\le e^{-(n+1)^2},\qquad R_i<R_{i-1}/4\quad(i>1),\qquad
 C_T K_0^2 R_i\sum_{j<i}L_j\le\eta_n/2
 .
\end{equation}
At step \(i\) the sum is finite and already fixed. These are solely
upper bounds on \(R_i\). The strips \(R_i<b<2R_i\) are disjoint.

\paragraph{Lift and regularity.}
For \(r>0\), define
\[
 Q_{i,0}(X)=\operatorname{sgn}(z)\frac{\omega_{i,0}(r,|z|)}{r},\qquad
 \Omega_{i,0}(X)=(x_2,-x_1,0)Q_{i,0}(X),
\]
with zero extension on the axis, and set \(\Omega_0=\sum_i\Omega_{i,0}\).
Each summand is smooth, azimuthal and
divergence-free. Disjointness, \(\delta_n\to0\), and local finiteness off
the origin give a divergence-free \(\Omega_0\in C_c\), smooth away from
zero and vanishing at zero. The field
\(U_0=\nabla\times(-\Delta)^{-1}\Omega_0\) is solenoidal with curl
\(\Omega_0\). It belongs to \(L^2\), since the multiplier is bounded by
\(|\xi|^{-1}\), which is locally square integrable, and
\(\Omega_0\in L^1\cap L^2\).
The lift is equivariant under horizontal rotations and reflections and
under \(z\mapsto-z\). Indeed, for each such orthogonal map \(O\),
\(\Omega_0(OX)=\det(O)O\Omega_0(X)\), so uniqueness of the finite-energy
divergence-free reconstruction gives \(U_0(OX)=OU_0(X)\).

Set \(V_i=R_i^3\varepsilon_n^2\). The packet volume is at most \(CV_i\)
by cylindrical integration, and
\[
 \|\Omega_{i,0}\|_{12}\le C\delta_n V_i^{1/12},\qquad
 \|\Omega_{i,0}\|_{W^{1,12}}\le
 C\delta_n V_i^{1/12}(R_i\varepsilon_n)^{-1}.
\]
The angular derivative costs \(1/r\lesssim(R_i\varepsilon_n)^{-1}\)
on the support. Interpolation between these two bounds will cancel \(R_i\).

\subsection{Positive classical lifespan and continuation}
\label{axc:local}

Let \(\mathcal B=B^{1/4}_{12,1}(\mathbb R^3)\).
The real interpolation identity
\(\mathcal B=(L^{12},W^{1,12})_{1/4,1}\) yields
\begin{equation}\label{axc:besov}
 \begin{aligned}
 \|\Omega_{i,0}\|_{\mathcal B}
 &\le C\delta_n V_i^{1/12}(R_i\varepsilon_n)^{-1/4}
 =C\delta_n e^{n/4},\\
 \sum_i\|\Omega_{i,0}\|_{\mathcal B}
 &\le C\sum_{n\ge0}N_n\delta_ne^{n/4}
 =CA\sum_{n\ge0} e^{-n/4}<\infty .
 \end{aligned}
\end{equation}
We use the following estimates for divergence-free fields,
\begin{equation}\label{axc:BSbes}
 \|U\|_{B^{5/4}_{12,1}}\le C(\|U\|_2+\|\Omega\|_{\mathcal B}),
 \qquad \mathcal B\hookrightarrow C_b .
\end{equation}
Bernstein's inequality controls the low block by energy. On each annulus
of radius \(2^j\), the localized Biot--Savart operator has an \(L^1\)
kernel of norm \(O(2^{-j})\) by dilation. The embedding follows from
Bernstein and summability of the suprema of the dyadic pieces.
Thus \(U_0\in B^{5/4}_{12,1}\hookrightarrow C_b^1\).

For each block take one \(i\in I_n\) and one point
\(X_n=(R_i\varepsilon_n v,0,R_iw)\), using a fixed \(f(v,w)>0\).
For \(0<\gamma\le1\),
\[
 \frac{|\Omega_0(X_n)-\Omega_0(0)|}{|X_n|^\gamma}
 \gtrsim_\gamma \delta_nR_i^{-\gamma}
 \gtrsim_{\gamma,B}\exp\{\gamma(n+1)^2-6n\}\longrightarrow\infty .
\]
As curl is a linear combination of first derivatives, this proves
the asserted failure of Hölder regularity.

\paragraph{Local solution.}
Apply Guo--Li--Yin \cite[Theorem 1.1]{GLY2016} with viscosity zero,
dimension three and \((s,p,r_{\rm Besov})=(5/4,12,1)\). This gives a
unique solution in \(C([0,T_*);B^{5/4}_{12,1})\) with positive maximal
lifespan and a common positive restart time on every bounded ball.
The algebra property of \(\mathcal B\) follows from its embedding and
the first-difference norm. The Leray projection is bounded there since
\(1<12<\infty\). The projected equation therefore gives
\(\partial_t U,\nabla P\in C([0,T_*);\mathcal B)\).
Uniqueness preserves the orthogonal symmetries, hence absence of swirl
and the required parities. The identities \eqref{axc:flow} now apply.

On each compact time interval the velocity is bounded, so the vorticity
has support in a fixed ball and is continuous in \(L^1\cap L^2\).
The Biot--Savart reconstruction agrees with \(U\), since their difference
is harmonic and in \(L^{12}\) (the reconstruction is bounded and decays
as \(O(|X|^{-2})\)). More explicitly, separating frequencies at \(|\xi|=1\) gives
\[
 \|U(t)-U(s)\|_2\le C\bigl(\|\Omega(t)-\Omega(s)\|_1+
                              \|\Omega(t)-\Omega(s)\|_2\bigr).
\]
Projection of \eqref{axc:euler} in \(L^2\) and integration by
parts give \(\|U(t)\|_2=\|U_0\|_2\). Indeed \(U\cdot\nabla U\) is locally
bounded in time in \(L^2\), and the flux across a cutoff at radius \(R\)
is \(O(R^{-1}\|U\|_\infty\|U\|_2^2)\). The same argument for any two
classical solutions with difference \(W\) gives
\[
 \tfrac12\frac{d}{dt}\|W\|_2^2\le \|DU\|_\infty\|W\|_2^2.
\]
Here the projected identity also follows by testing against compactly
supported solenoidal fields, dense in the solenoidal \(L^2\) space.
Thus uniqueness holds in the stated classical class.

\paragraph{Continuation for the constructed datum.}
Write \(\mathcal X_t\) for the Cartesian flow and define
\[
 G(t)=\|DU(t)\|_\infty,\qquad Y(t)=\int_0^t G(s)\,ds .
\]
By \eqref{axc:flow}, each packet has the representation
\begin{equation}\label{axc:Q}
 Q_i(t)=Q_{i,0}\circ\mathcal X_t^{-1},\qquad
 \Omega_i(t,X)=(x_2,-x_1,0)Q_i(t,X).
\end{equation}
The corresponding nonnegative meridional packets \(\omega_i\) are
transported as measures and sum to \(\omega\). Their supports stay
disjoint, and \(M_i,L_i\) in \eqref{axc:ML} are conserved.

The flow and its inverse have Lipschitz constants at most \(e^{Y(t)}\).
Invariance of the axis implies \(e^{-Y(t)}r(0)\le r(t)\le e^{Y(t)}r(0)\).
Since \(\|DQ_{i,0}\|_\infty\le C\delta_n(R_i\varepsilon_n)^{-2}\), we obtain
\begin{equation}\label{axc:Domega}
 \|\Omega_i(t)\|_\infty\le C\delta_ne^{Y(t)},\qquad
 \|D\Omega_i(t)\|_\infty\le
 C\frac{\delta_ne^{2Y(t)}}{R_i\varepsilon_n}.
\end{equation}
The factors in the derivative bound come from differentiating
\eqref{axc:Q}, using \(\|D\mathcal X_t^{-1}\|_\infty\le e^{Y(t)}\)
and \(r(t)\le 2R_i\varepsilon_ne^{Y(t)}\) on the packet.
Volume preservation and \eqref{axc:besov} now give
\[
 \|\Omega(t)\|_{\mathcal B}\le
 C e^{2Y(t)}\sum_{n\ge0}N_n\delta_n e^{n/4}
 =CA e^{2Y(t)}\sum_{n\ge0}e^{-n/4}<\infty .
\]
If \(T_*<\infty\) and \(Y\) stayed bounded, \eqref{axc:BSbes} and the
uniform restart time would give an extension. Hence
\begin{equation}\label{axc:continuation}
 T_*<\infty\quad\Longrightarrow\quad
 \int_0^{T_*}G(s)\,ds=\infty .
\end{equation}
A classical extension through such a \(T_*\) is excluded by uniqueness
and the bounded-gradient requirement. For fixed \(t<T_*\),
\(\mathcal X_t0=0\), and \eqref{axc:Q} gives
\[
 \frac{|\Omega(t,\mathcal X_t X_n)|}{|\mathcal X_t X_n|^\gamma}
 \ge e^{-(1+\gamma)Y(t)}
 \frac{|\Omega_0(X_n)|}{|X_n|^\gamma}.
\]
Thus the failure of every positive Hölder exponent persists, even
though the critical Besov norm is finite at every such time.

\subsection{Strain from earlier packets and the velocity error}
Define the strain of a packet, the accumulated strain from its predecessors
and the accumulated strain through block \(n\), respectively, by
\begin{equation}\label{axc:clocks}
 J_i(t)=J(\omega_i(t)),\quad
 \sigma_i(t)=\int_0^t\sum_{j<i}J_j(s)\,ds,\quad
 B_n(t)=\int_0^t\sum_{k=0}^n\sum_{i\in I_k}J_i(s)\,ds .
\end{equation}
These are finite sums or integrals of continuous functions because each
fixed packet stays separated from zero on compact time intervals.
Set \(B_{-1}=0\). Positivity gives
\begin{equation}\label{axc:sandwich}
 B_{n-1}\le\sigma_i\le B_n\quad(i\in I_n),\qquad
 \lambda=\sum_i J_i .
\end{equation}
The last identity follows from \eqref{axc:strain} by monotone convergence.
By \eqref{axc:T} and \eqref{axc:ML},
\begin{equation}\label{axc:BU}
 0\le J_i\le C_0\delta_ne^n,\qquad
 0\le B_n'\le C_0A\sum_{k=0}^n e^{k/2}\le C_U A e^{n/2}.
\end{equation}

\begin{lemma}[Uniform velocity error]\label{axc:velerr}
For \(i\in I_n\), \(t<T_*\) and \(|x|\le K_0R_i\),
\begin{equation}\label{axc:E}
 |u(t,x)-\sigma_i'(t)Lx|\le\eta_n R_i .
\end{equation}
\end{lemma}
\begin{proof}
For \(j<i\), sum the Taylor errors in \eqref{axc:T}. Their total is at most
\(C_TK_0^2R_i^2\sum_{j<i}L_j\le\eta_nR_i/2\) by \eqref{axc:radii}.
For \(j\ge i\), \(j\in I_k\), split the velocity integral at
\(d=R_j\varepsilon_k\sqrt{R_j/R_i}\le R_i\). On \(|x-y|\le d\) we have
\(\alpha\le(K_0+1)R_i\), hence \(\omega_j(t,y)\le(K_0+1)L_jR_i\).
On the complement use only \(M_j\). Equations
\eqref{axc:Kbound} and \eqref{axc:ML} give
\begin{equation}\label{axc:split}
 \int_Q |K(x,y)|\omega_j(t,y)\,dy
 \le 2\pi(K_0+1)L_jR_i d+M_j/d
 = C_K\delta_k\sqrt{R_iR_j}.
\end{equation}
For \(k>n\), \(\delta_k/\delta_n\le2e^{-6(k-n)}<1\) by \eqref{axc:sizes}.
Since \(R_j\le4^{-(j-i)}R_i\), the whole tail is at most
\(C_K\delta_n R_i\sum_{l\ge0}2^{-l}=2C_K\delta_nR_i\le\eta_nR_i/2\).
This also justifies summing the tail under the velocity integral.
The estimate uses only the conserved \(M_j,L_j\) for \(j\ge i\), so it
requires no prior control of the shapes of the smaller packets.
\end{proof}

\begin{lemma}[Deformation of a packet]\label{axc:traj}
For \(i\in I_n\), let \((a(t),b(t))=\Phi_t(a_0,b_0)\) start in
\(\operatorname{supp}\omega_{i,0}\). If \(t<\min\{1,T_*\}\) and
\(\sigma_i(t)\le n+S\), then
\begin{equation}\label{axc:shape}
 \frac34\le\frac{a(t)}{R_i e^{\sigma_i(t)-3n}}\le\frac94,\qquad
 \frac34\le\frac{b(t)}{R_i e^{-2\sigma_i(t)}}\le\frac94 .
\end{equation}
In particular, \(n\le\sigma_i(t)\le n+1\) implies
\begin{equation}\label{axc:gain}
 J_i(t)\ge c_*\delta_n e^n .
\end{equation}
\end{lemma}
\begin{proof}
Fix such a \(t\). Since \(\sigma_i\) is nondecreasing, its upper bound
holds on \([0,t]\). Stop only at the first exit from \(|x|<K_0R_i\).
Until this exit, variation of constants in \eqref{axc:E} yields for \(s\le t\)
\[
 \begin{aligned}
 |a(s)-a_0e^{\sigma_i(s)}|
 &\le\eta_nR_i\int_0^s e^{\sigma_i(s)-\sigma_i(v)}\,dv
 \le \eta_nR_i e^{\sigma_i(s)},\\
 |b(s)-b_0e^{-2\sigma_i(s)}|
 &\le\eta_nR_i\int_0^s e^{-2(\sigma_i(s)-\sigma_i(v))}\,dv
 \le\eta_nR_i .
 \end{aligned}
\]
After division by the scales in \eqref{axc:shape} the errors are at
most \(\eta_ne^{3n}\le1/4\) and \(\eta_ne^{2(n+S)}\le1/4\).
Both initial scaled coordinates lie in \([1,2]\). This proves
\eqref{axc:shape} up to the exit. The resulting upper bounds
\(a\le(9/4)e^S R_i,\ b\le(9/4)R_i\) exclude that exit.

For \(n\le\sigma_i\le n+1\) the entire packet lies in
\(R_i e^{-2n}\mathcal R\). Homogeneity and mass conservation give
\[
 J_i\ge c_*(R_i e^{-2n})^{-2}M_i=c_*\delta_n e^n .
\]
\end{proof}

\subsection{A bound on the remaining lifespan}
Write \(\tau=\min\{1,T_*\}\). If \(t<\tau\), \(B_{n-1}(t)\ge n\) and
\(B_n(t)<n+1\), then \eqref{axc:sandwich} implies
\(n\le \sigma_i(t)<n+1\) simultaneously for all \(i\in I_n\).
Thus the conditional estimate \eqref{axc:gain} gives
\begin{equation}\label{axc:block}
 B_n'(t)\ge\sum_{i\in I_n}J_i(t)
 \ge c_*N_n\delta_ne^n=c_*Ae^{n/2}.
\end{equation}
Set \(w_n=(c_*A)^{-1}e^{-n/2}\) and
\(\mathcal T_m=\sum_{k>m}w_k\) for \(m\ge-1\).
In particular \(\mathcal T_{-1}=T_d<1\).

\begin{lemma}[Remaining lifespan]\label{axc:wait}
For every integer \(m\ge-1\) and every \(s\in[0,\tau)\),
\begin{equation}\label{axc:remaining}
 B_m(s)\ge m+1
 \quad\Longrightarrow\quad
 \tau-s\le \mathcal T_m=\frac{e^{-(m+1)/2}}{c_*A(1-e^{-1/2})}.
\end{equation}
\end{lemma}
\begin{proof}
Suppose \(B_m(s)\ge m+1\) and \(s+\mathcal T_m<\tau\). Put \(d_m=s\) and
\(d_k=d_{k-1}+w_k\) for \(k>m\). Inductively \(B_k(d_k)\ge k+1\).
Indeed, \(B_k(d_{k-1})\ge B_{k-1}(d_{k-1})\ge k\).
If \(B_k\) has reached \(k+1\) by \(d_k\), monotonicity suffices.
Otherwise \eqref{axc:block} holds on the whole interval
\([d_{k-1},d_k]\), so \(B_k\) gains at least
\(c_*Ae^{k/2}w_k=1\), a contradiction.
Hence for every \(k>m\),
\[
 k+1\le B_k(d_k)\le\int_0^{s+\mathcal T_m}\lambda(v)\,dv .
\]
The right side is finite by classical regularity on the compact
interval \([0,s+\mathcal T_m]\). This proves the implication.
\end{proof}

At \(m=-1,s=0\) the hypothesis is \(B_{-1}(0)=0\).
Thus \(\tau\le T_d<1\), whence \(\tau=T_*\). By \eqref{axc:continuation},
\begin{equation}\label{axc:first}
 0<T_*\le T_d<1,\qquad \lim_{t\uparrow T_*}Y(t)=\infty .
\end{equation}
Only \eqref{axc:shape} for \(n\le\sigma_i\le n+1\) was used in this
induction. It has not been assumed that all levels are reached during
the actual lifespan.

\section{Bounded vorticity and singular velocity gradient}
\label{axc:sec2}
\subsection{The strain experienced by each packet}
Fix \(n\) and \(t<T_*\). If \(B_n(t)\ge n+1\), continuity gives a first
\(s_n\in[0,t]\) with \(B_n(s_n)=n+1\). From \eqref{axc:BU}
and Lemma~\ref{axc:wait},
\[
 B_n(t)\le n+1+C_UAe^{n/2}(t-s_n)
 \le n+1+C_UAe^{n/2} \mathcal T_n=n+S-1.
\]
If the level has not been reached, \(B_n(t)<n+1\le n+S-1\).
Thus the same bound holds for every block and every \(t<T_*\).

\begin{proposition}[Uniform vorticity bound]\label{axc:vortbound}
With \(C_\omega=9C_f e^{S-1}/(4B)\), for all \(N\ge0\),
\begin{equation}\label{axc:omegauniform}
 \sup_{t<T_*}\left\|\sum_{n\ge N}\sum_{i\in I_n}\Omega_i(t)\right\|_\infty
 \le C_\omega e^{-5N}.
\end{equation}
\end{proposition}
\begin{proof}
We have just established, without using a bound on the total vorticity,
\begin{equation}\label{axc:overshoot}
 \sigma_i(t)\le B_n(t)\le n+S-1<n+S
 \quad(i\in I_n,\ t<T_*).
\end{equation}
For every initial label in the packet, Lemma~\ref{axc:traj} therefore
holds throughout the lifespan. By transport of the individual potential
vorticity and \eqref{axc:shape},
\[
 \begin{aligned}
 \|\Omega_i(t)\|_\infty=\|\omega_i(t)\|_\infty
 &\le L_i\,\sup_{\operatorname{supp}\omega_i(t)}a\\
 &\le\frac{C_f\delta_n}{R_i e^{-3n}}\,
       \frac94 R_i e^{\sigma_i(t)-3n}
 \le \frac94 C_f\delta_ne^{n+S-1}
 \le C_\omega e^{-5n}.
 \end{aligned}
\]
At each \(t<T_*\), \(\mathcal X_t\) is injective, and \eqref{axc:Q}
places the packet supports in the images of disjoint initial supports.
Thus at each \(X\) the tail contains at most one nonzero term.
Taking the supremum over indices gives \eqref{axc:omegauniform} with
no factor \(N_n\). No assertion about disjointness at \(T_*\) is needed.
\end{proof}

Taking \(N=0\) proves \eqref{axc:separation}. Equation \eqref{axc:shape}
also puts \(\operatorname{supp}\Omega_i(t)\) inside \(\{|X|\le K_0R_i\}\).
The total support stays in a fixed ball. The compensation in
\eqref{axc:overshoot} is exact in the block index. The upper rate
\(C_UAe^{n/2}\) comes from conserved quantities alone, and the remaining
time \(\mathcal T_n\) is proportional to \(A^{-1}e^{-n/2}\).

\paragraph{Size of the bound.}
In particular, given any \(T_0,\epsilon>0\), one can choose \(A\)
so that \(T_d<\min\{T_0,1\}\), then \(B\) large enough that
\(C_\omega\le\epsilon\), and finally the radii in \eqref{axc:radii}.
The construction gives a single datum for these choices.
The estimate concerns the vorticity amplitude. It asserts no smallness
of the initial critical Besov norm.

\subsection{Control of the full gradient by the strain at the origin}
\begin{lemma}\label{axc:fullgradient}
Throughout the lifespan,
\begin{equation}\label{axc:G}
 2\lambda(t)\le G(t)\le C\bigl(1+Y(t)+\lambda(t)\bigr).
\end{equation}
\end{lemma}
\begin{proof}
The lower bound is \eqref{axc:strain}. Away from the origin the sum is
locally finite. By disjointness, the support bound, \eqref{axc:Domega}
and \(\delta_n\varepsilon_n^{-1}\le B^{-1}e^{-3n}\),
\begin{equation}\label{axc:weightedgrad}
 \sup_{X\ne0}|X|\,|D\Omega(t,X)|\le C e^{2Y(t)} .
\end{equation}
Fix \(X\ne0\) and write \(\rho=|X|\). At fixed time the differentiated
Biot--Savart law in \(\mathbb R^3\) gives a constant tensor
applied to \(\Omega(X)\) plus a principal value with kernel \(\mathcal H\).
Its entries are linear combinations of
\((3Z_jZ_k-|Z|^2\delta_{jk})/(4\pi|Z|^5)\), up to sign.
Thus \(\mathcal H\) has zero spherical mean,
\(|\mathcal H(Z)|\le C|Z|^{-3}\) and \(|D\mathcal H(Z)|\le C|Z|^{-4}\).
This formula is pointwise here since \(\Omega\) is locally \(C^1\) near \(X\).

In \(|X-Z|<d=(\rho/2)e^{-2Y}\), subtract \(\Omega(X)\).
On the segment joining \(X\) to \(Z\) the distance to zero is at least
\(\rho/2\). Thus \eqref{axc:weightedgrad} gives
\[
 \int_{|X-Z|<d}|\mathcal H(X-Z)|\,|\Omega(Z)-\Omega(X)|\,dZ
 \le \frac{C e^{2Y}}{\rho}
     \int_{|W|<d}|W|^{-2}\,dW\le C .
\]
In \(d\le|X-Z|<\rho/2\) use \eqref{axc:omegauniform} to get a bound
\(C\log(\rho/(2d))=2CY\). The region
\(|Z|\le2\rho,\ |X-Z|\ge\rho/2\) contributes at most a constant.

In \(|Z|>2\rho\), replacing \(\mathcal H(X-Z)\) by \(\mathcal H(-Z)\)
costs at most \(C\rho\int_{2\rho}^\infty s^{-2}ds\le C\).
The remaining integral is the gradient at zero due to
\(\mathbf1_{\{|Z|>2\rho\}}\Omega(Z)\). The radial cutoff preserves the
symmetries and solenoidality, since the vorticity is tangent to spheres.
Differentiation at zero is now away from the support, giving exactly
\[
 \operatorname{diag}(1,1,-2)
 \int_{|y|>2\rho} F(y)\omega(y)\,dy .
\]
Its norm is at most \(2\lambda\) by positivity. Combining the estimates
and using continuity of \(DU\) at zero proves \eqref{axc:G}.
\end{proof}

\subsection{The rate of breakdown}
\label{axc:rateproof}

From \(Y'=G\), \eqref{axc:G}, and \(T_*<1\), Grönwall's inequality gives
\begin{equation}\label{axc:lambdaint}
 Y(t)\le C\left(1+\int_0^t\lambda(s)\,ds\right),\qquad
 \int_0^{T_*}\lambda(s)\,ds=\infty ,
\end{equation}
where the second assertion uses \eqref{axc:first}. To get a pointwise rate
we compare each strain with an increasing function. The strain of an
individual packet need not itself be monotone.

For \(i\in I_n\), \eqref{axc:shape} and \eqref{axc:overshoot} give
\[
 a\asymp R_i e^{\sigma_i-3n},\qquad b\asymp R_i e^{-2\sigma_i},
 \qquad a/b\le 3e^{3S}.
\]
It follows that \(F(a,b)=\tfrac32(a^2/b^4)(1+(a/b)^2)^{-5/2}
\asymp_S R_i^{-2}e^{-6n+10\sigma_i}\) everywhere on this packet.
Multiplication by its conserved mass now gives
\begin{equation}\label{axc:Z}
 J_i(t)\asymp_S Z_i(t):=\delta_n e^{-9n+10\sigma_i(t)},\qquad
 \lambda(t)\asymp_S Z(t):=\sum_i Z_i(t).
\end{equation}
All comparison constants are independent of \(t\) and \(i\).
Since the \(Z_i\) are nondecreasing and \(\lambda\) is locally bounded,
\(Z\) is nondecreasing and locally bounded. By \eqref{axc:lambdaint},
\(Z(t)\to\infty\) as \(t\uparrow T_*\).

The triangular dependence of \(\sigma_i\) on the preceding packets is
important here. Integrate each identity
\(Z_i'=10Z_i\sum_{j<i}J_j\) before summing. Tonelli's theorem gives
\[
 Z(t)-Z(0)
 =10\int_0^t\sum_i Z_i(s)\sum_{j<i}J_j(s)\,ds .
\]
The integrand is bounded by \(C Z^2\) on compact time intervals. Thus \(Z\)
is locally absolutely continuous, and for almost every \(t<T_*\),
\begin{equation}\label{axc:riccati}
 Z'(t)\asymp_S
 \sum_{j<i}Z_i(t)Z_j(t)
 =\tfrac12\left(Z(t)^2-\sum_i Z_i(t)^2\right).
\end{equation}
By \eqref{axc:overshoot} and \eqref{axc:sizes},
\(Z_i\le\delta_ne^{n+10S}\le C\), so the diagonal sum is at most \(CZ\).
For \(t\) sufficiently close to \(T_*\) we therefore have
\(cZ^2\le Z'\le CZ^2\) almost everywhere. Integration of
\(- (1/Z)'=Z'/Z^2\), using \(1/Z\to0\), yields
\[
 c(T_*-t)\le \frac{1}{Z(t)}\le C(T_*-t).
\]
Equations \eqref{axc:Z} and \eqref{axc:lambdaint} give
\(\lambda(t)\asymp(T_*-t)^{-1}\) and
\(Y(t)\le C(1+|\log(T_*-t)|)\). Lemma~\ref{axc:fullgradient}
then proves \eqref{axc:rate}.

\paragraph{Where the growth occurs.}
The off-diagonal sum in \eqref{axc:riccati} expresses the interaction of
distinct scales. For comparison, at the origin \(\Omega(t,0)=0\) for all
\(t<T_*\). Thus the entire matrix \(DU(t,0)\) is symmetric. Its growing
eigenvalues in \eqref{axc:strain} belong to the rate-of-strain tensor
\((DU+DU^\top)/2\), while the skew-symmetric part vanishes there.

\subsection{Completion of the proof of Theorem~\ref{axc:main}}
\label{axc:proof}
\paragraph{What remains to prove.}
Sections~\ref{axc:initialdata}--\ref{axc:local} establish the stated
properties of \(U_0\), local existence, uniqueness and energy conservation.
By \eqref{axc:first}, \(0<T_*<1\) and
\(\int_0^{T_*}\|DU(t)\|_\infty\,dt=\infty\). Together with the uniform
vorticity bound in Proposition~\ref{axc:vortbound}, this proves
\eqref{axc:separation}. Section~\ref{axc:rateproof} gives the two-sided
rate \eqref{axc:rate}. It remains to prove uniform convergence of both
fields and the loss of differentiability in \eqref{axc:trace}.


\paragraph{Step 1. Convergence of the inverse flow.}
The vorticity is bounded uniformly in \(L^1\cap L^\infty\), so the
three-dimensional Biot--Savart kernel gives, for \(0<h=|X-X'|\le1/2\),
\begin{equation}\label{axc:loglip}
 \|U(t)\|_\infty\le C,\qquad
 |U(t,X)-U(t,X')|\le C h\log(e/h).
\end{equation}
Indeed the kernel is \(O(|Z|^{-2})\). The balls of radius \(2h\) about
the observation points contribute \(O(h)\), and off these balls the
gradient bound \(C|Z|^{-3}\) gives \(Ch\int_{2h}^1 ds/s\) up to unit
distance and \(O(h)\) farther out. All constants are uniform in time.

Apply this estimate to the separation of two backward trajectories.
While the separation \(l\) is at most \(1/2\), it satisfies
\(l'\le Cl\log(e/l)\) in backward elapsed time. Integration yields
\(l(s)\le e(l(0)/e)^{\exp(-Cs)}\).
For sufficiently small \(l(0)\) the bound stays below \(1/2\) up to
\(s=1\). Thus all \(\mathcal X_t^{-1}\) have a common modulus of continuity
\(\mu\) at small distances. For \(s<t<T_*\), bounded velocity gives
\(\sup_X|\mathcal X_s\mathcal X_t^{-1}X-X|\le C(t-s)\). Applying
\(\mathcal X_s^{-1}\) shows that
\[
 \sup_X|\mathcal X_t^{-1}X-\mathcal X_s^{-1}X|
 \le \mu(C(t-s))
\]
for \(t-s\) small. In particular the inverses are uniformly Cauchy.

\paragraph{Step 2. Uniform convergence of vorticity and velocity.}
For each fixed \(i\), \eqref{axc:Q} gives uniform convergence to a
continuous field \(\Omega_{i,*}\), because \(Q_{i,0}\) is globally
Lipschitz and all fields vanish outside a fixed ball. The uniform tail
bound \eqref{axc:omegauniform} gives
\(\Omega(t)\to\Omega_*=\sum_i\Omega_{i,*}\) uniformly on \(\mathbb R^3\).
The common support bound gives convergence in \(L^1\) as well. Splitting
the Biot--Savart integral at unit distance yields uniform convergence
\(U(t)\to U_*=\nabla\times(-\Delta)^{-1}\Omega_*\).

\paragraph{Step 3. Loss of differentiability at the origin.}
For each fixed \(i\in I_n\), the limiting packet \(\omega_{i,*}\)
is nonnegative and its support stays away from the origin since
\(b\ge(3/4)R_i e^{-2(n+S)}\). Thus \(J_i(t)\to J(\omega_{i,*})\).
By \eqref{axc:Z}, the monotone convergence theorem for \(Z_i(t)\), and
positivity,
\[
 J(\omega_*)=\sum_i J(\omega_{i,*})
 \ \ge\ c\sum_i\lim_{t\uparrow T_*}Z_i(t)
 =c\lim_{t\uparrow T_*} Z(t)=\infty .
\]
The integrand of \eqref{axc:edge} is nonnegative. Fatou's lemma along
any sequence \(a\downarrow0\) gives
\[
 \liminf_{a\downarrow0}\frac{U_*^r(a,0)}{a}\ge J(\omega_*)=\infty .
\]
Since \(U_*(0)=0\), the limiting velocity fails to be Lipschitz at the
origin. This proves \eqref{axc:trace} and completes the proof of
Theorem~\ref{axc:main}.  \hfill\(\square\)

\section{The Beale--Kato--Majda criterion at critical regularity}
\label{axc:sec3}

\subsection{The role of the Sobolev hypothesis}
For a smooth three-dimensional Euler solution with finite maximal
Sobolev lifespan \(T\), the Beale--Kato--Majda criterion
\cite{axc:BKM} requires
\[
 \int_0^T\|\nabla\times U(t)\|_{L^\infty(\mathbb R^3)}\,dt=\infty .
\]
We recall the estimate behind this implication for \(U_0\in H^s\),
\(s>5/2\), in order to identify precisely where its proof uses regularity
beyond a continuous velocity gradient.

Let \(S_0\) denote a smooth low-frequency cutoff and let \(\Delta_j\),
\(j\ge0\), be the remaining Littlewood--Paley projections at frequencies
\(|\xi|\sim 2^j\). The symbol mapping \(\Omega\) to \(DU\) is homogeneous
of degree zero and smooth away from zero. After insertion of a smooth
cutoff equal to one on the annulus, its convolution kernel has uniformly
bounded \(L^1\) norm. Consequently
\[
 \|S_0DU\|_\infty\le C\|U\|_2,\qquad
 \|\Delta_j DU\|_\infty\le C\|\Delta_j\Omega\|_\infty
 \le C'\|\Omega\|_\infty .
\]
For \(j>N\), Bernstein's inequality and Cauchy--Schwarz instead give
\[
 \sum_{j>N}\|\Delta_j DU\|_\infty
 \le C\sum_{j>N} 2^{5j/2}\|\Delta_j U\|_2
 \le C_s\,2^{-(s-5/2)N}\|U\|_{H^s}.
\]
In particular,
\begin{equation}\label{axc:logBKM}
 G\le C_s\bigl(\|U_0\|_2+(N+1)\|\Omega\|_\infty
             +2^{-(s-5/2)N}\|U\|_{H^s}\bigr).
\end{equation}
Taking \(N=\lceil\log_2(e+\|U\|_{H^s})/(s-5/2)\rceil\) and using
the Sobolev energy estimate
\(d\|U\|_{H^s}/dt\le C_sG\|U\|_{H^s}\) gives, for
\(W=\log(e+\|U\|_{H^s})\),
\[
 W'\le C_s(1+\|U_0\|_2)+C_s\|\Omega\|_\infty W .
\]
Thus finite integrated maximum vorticity controls \(W\) on a finite
time interval and permits Sobolev continuation.

\subsection{A counterexample at critical Besov regularity}
\label{axc:counterexample}
\begin{corollary}[Failure of continuation under \(L^1_tL^\infty_x\) vorticity control]
\label{axc:norms}
The condition \(\Omega\in L^1(0,T;L^\infty(\mathbb R^3))\) does not
guarantee continuation of Euler solutions in
\(C([0,T);B^{5/4}_{12,1}(\mathbb R^3))\).
For the solution of Theorem~\ref{axc:main},
\[
 \lim_{t\uparrow T_*}\|U(t)\|_{B^{5/4}_{12,1}}=\infty
 \qquad\text{and}\qquad
 \sup_{t<T_*}\|\Omega(t)\|_\infty<\infty .
\]
The two vorticity integrals satisfy
\begin{equation}\label{axc:contrast}
 \int_0^{T_*}\|\Omega(t)\|_\infty\,dt<\infty,\qquad
 \int_0^{T_*}\|\Omega(t)\|_{\dot B^0_{\infty,1}}\,dt=\infty .
\end{equation}
The second integral also diverges with \(B^0_{\infty,1}\) or \(B^{1/4}_{12,1}\).
For each fixed \(N\ge0\) and all \(t\) sufficiently close to \(T_*\),
\begin{equation}\label{axc:hightail}
 \sum_{j>N}\|\Delta_j\Omega(t)\|_\infty\ge\frac{c}{T_*-t}.
\end{equation}
The constant \(c>0\) is independent of \(N\), while the time at which
this lower bound starts may depend on \(N\).
\end{corollary}
\begin{proof}
Section~\ref{axc:local} gives \(U\in C([0,T_*);B^{5/4}_{12,1})\).
The embedding into \(C_b^1\) and \eqref{axc:rate} imply
\(\|U(t)\|_{B^{5/4}_{12,1}}\ge cG(t)\to\infty\), excluding continuation
in this space. Yet Proposition~\ref{axc:vortbound} gives
\(\int_0^{T_*}\|\Omega(t)\|_\infty\,dt\le T_*C_\omega<\infty\).

For the second integral, the annular multiplier estimate gives
\begin{equation}\label{axc:high}
 G(t)\le C\left(\|U_0\|_2+\sum_{j\ge0}\|\Delta_j\Omega(t)\|_\infty\right).
\end{equation}
The sum is finite for each \(t<T_*\) by Bernstein and
\(\Omega(t)\in B^{1/4}_{12,1}\), but its time integral diverges by
\eqref{axc:first}. Each of the three stated Besov norms dominates this
sum up to a constant. The homogeneous low frequencies are summable since
\(\|\Delta_j\Omega\|_\infty\le C2^{5j/2}\|U_0\|_2\) for \(j<0\).

For the sharper assertion, subtract the contribution of \(0\le j\le N\)
in \eqref{axc:high}. The result is
\[
 \sum_{j>N}\|\Delta_j\Omega(t)\|_\infty
 \ge C^{-1}G(t)-\|U_0\|_2-C'(N+1)C_\omega .
\]
For fixed \(N\), \eqref{axc:rate} gives \eqref{axc:hightail}.
\end{proof}

\paragraph{Scope of the counterexample.}
The classical Beale--Kato--Majda theorem remains valid for Sobolev
solutions with \(s>5/2\). The initial data here lie outside every such
\(H^s\). At critical Besov regularity the continuation criterion in
\cite[Theorem 2.2(ii)]{axc:Chae} uses the second integral in
\eqref{axc:contrast}. That integral diverges here, as the criterion requires.
Replacing \(\dot B^0_{\infty,1}\) by \(L^\infty\) would incorrectly
predict continuation past \(T_*\).

\paragraph{Individual frequencies.}
Uniform convergence to \(\Omega_*\) makes
\(\{\Omega(t):0\le t\le T_*\}\) compact in \(C_0(\mathbb R^3)\), with
\(\Omega(T_*)=\Omega_*\). On \(C_0\), the operators \(\Delta_j\) are
uniformly bounded and tend strongly to zero by cancellation and uniform
continuity. A finite net for this compact set therefore gives
\[
 \lim_{j\to\infty}\sup_{0\le t\le T_*}\|\Delta_j\Omega(t)\|_\infty=0 .
\]
Thus even this uniform decay of the individual blocks is compatible
with \eqref{axc:hightail}. The loss occurs in summation over frequencies.

\subsection{Sharpness of the frequency summation exponent}

In Proposition~\ref{axc:qsharp} we modify the construction to obtain
a single solution that breaks down at \(T_*\) and satisfies
\[
 \Omega\in C([0,T_*];\dot B^0_{\infty,q})
 \quad(1<q\le\infty),\qquad
 \int_0^{T_*}\|\Omega(t)\|_{\dot B^0_{\infty,1}}\,dt=\infty .
\]
Thus no \(q>1\) can replace \(q=1\) in the critical Besov continuation criterion.

\begin{proposition}\label{axc:qsharp}
For the datum in \eqref{axc:sizes}, \(\Omega\) extends continuously to
\([0,T_*]\) in \(\dot B^0_{\infty,q}\) for every \(q>11/10\), including
\(q=\infty\). A single modification gives this conclusion simultaneously
for all \(q>1\), while retaining Theorem~\ref{axc:main} and
Proposition~\ref{axc:norms}. Both statements hold also in \(B^0_{\infty,q}\).
\end{proposition}
\begin{proof}
For the modification take
\[
 N_n=\lceil BA e^{11n/2+n^2}\rceil,\qquad
 \delta_n=Ae^{-n/2}/N_n,\qquad R_i\le e^{-(n+1)^3}
 \quad (i\in I_n),
\]
retaining the other requirements in \eqref{axc:radii}. Then
\(\delta_n\) lies between \(e^{-6n-n^2}/(2B)\) and \(e^{-6n-n^2}/B\).
The cubic exponent preserves \(\delta_n R_i^{-\gamma}\to\infty\)
for every \(\gamma>0\). The upper bounds and the monotonicity used in
\eqref{axc:split} persist, and all block totals \(N_n\delta_n\) are
unchanged. Thus the preceding proofs apply to both choices.

For \(X\in\operatorname{supp}\Omega_i(t)\), \(i\in I_n\), retain the
cutoff in the last integral of Lemma~\ref{axc:fullgradient}. We have
\(|X|\ge(3/4)R_i e^{-2(n+S)}\) by \eqref{axc:shape}. A later packet
\(\ell>i\) can enter the region \(|Z|>2|X|\) only if
\(K_0 4^{-(\ell-i)}R_i>2|X|\). Hence at most \(C(1+n)\) such indices
enter, and each \(J_\ell\le C\) by \eqref{axc:BU}. The terms with \(\ell\le i\)
sum to at most \(B_n'\). The same near-field bounds therefore give
\[
 |DU(t,X)|\le C(1+n+Y(t)+B_n'(t)).
\]
This has time integral at most \(C(1+n)\) on every trajectory of the
packet by \eqref{axc:overshoot} and the logarithmic bound on \(Y\)
following \eqref{axc:riccati}. The inverse flow derivative along each
such trajectory is bounded by \(e^{C(1+n)}\) by its matrix ODE.
Differentiating \eqref{axc:Q} and using \eqref{axc:shape} yields
\(\|D\Omega_i(t)\|_\infty\le C\delta_n e^{C(1+n)}/R_i\).

Set \(a_n=\delta_ne^n\). The proof of \eqref{axc:omegauniform} gives
\(\|\Omega_i(t)\|_\infty\le Ca_n\) and support in a ball of radius
\(K_0R_i\). For \(j\in\mathbb Z\), put \(x=2^jR_i\).
The kernel bounds and cancellation give
\[
 \|\Delta_j\Omega_i(t)\|_\infty
 \le C a_n \min\{x^3,1,e^{C(1+n)}/x\}.
\]
Indeed the first term uses the kernel supremum \(C2^{3j}\) and the
last uses its absolute first moment \(C2^{-j}\). Summation in \(j\)
costs \(C(1+n)\), with two geometric tails. For
\(W_n=\sum_{i\in I_n}\Omega_i\), disjointness gives
\(\|W_n\|_\infty\le Ca_n\). Thus \(b_j=\|\Delta_j W_n\|_\infty\) satisfies
\(\|b\|_{\ell^\infty}\le Ca_n\) and, by the triangle inequality,
\(\|b\|_{\ell^1}\le Ca_nN_n(1+n)\). Interpolation gives
\[
 \|W_n\|_{\dot B^0_{\infty,q}}
 \le C a_n[N_n(1+n)]^{1/q}
 = CA e^{n/2} N_n^{1/q-1}(1+n)^{1/q}.
\]
For the original weights, the exponential factor is
\(e^{(11/q-10)n/2}\). The modification supplies the additional
factor \(e^{-(1-1/q)n^2}\), giving summability in the stated ranges.
Each finite block is continuous through \(T_*\) in this norm by uniform
convergence and the summable dyadic majorant for each packet. Uniform
summability over blocks gives the claim. The inhomogeneous low block
is controlled by uniform convergence.
\end{proof}

In both examples \(\Omega_*\notin\dot B^0_{\infty,1}\). Indeed,
\(U_*\in L^2\) by Fatou. If the dyadic vorticity norms were summable,
the multiplier estimate in \eqref{axc:high} would give a uniformly
convergent series for \(DU_*\), contradicting \eqref{axc:trace}.
Thus even continuity through \(T_*\) in every \(\dot B^0_{\infty,q}\)
with \(q>1\) cannot replace the critical \(q=1\) hypothesis.

\subsection{Range of critical Besov exponents}

The fixed example belongs to \(C([0,T_*);B^{1+3/p}_{p,1})\) for every
finite \(p>6\). Indeed, fix \(t_0<T_*\). Interpolating the packet bounds
\eqref{axc:Domega} with \(L^p\) volume factor \(V_i^{1/p}\) and
exponent \(3/p\) gives, uniformly on \([0,t_0]\),
\[
 \|\Omega_i(t)\|_{B^{3/p}_{p,1}}
 \le C_{p,t_0}\delta_n V_i^{1/p}(R_i\varepsilon_n)^{-3/p}
 =C_{p,t_0}\delta_ne^{3n/p}.
\]
Each packet is continuous in \(W^{1,p}\) in time by \eqref{axc:Q}
and the \(C^1\) flow on compact sets. The series converges uniformly
in this Besov norm since
\(\sum_n N_n\delta_ne^{3n/p}=A\sum_n e^{-(1/2-3/p)n}<\infty\).
The analogue of \eqref{axc:BSbes} with the low block controlled by
\(L^2\) gives the claimed velocity regularity. In each of these spaces
continuation through \(T_*\) would bound \(G\).

\paragraph{Variation of the weights.}
For any prescribed finite \(p>3\) one can obtain an example for that
\(p\) by modifying the weights. Choose
\(\max\{1/2,3/p\}<\kappa<1\) and put \(\nu=1-\kappa\). Replace
\eqref{axc:sizes} by
\[
 \varepsilon_n=e^{-3n},\qquad
 N_n=\lceil BAe^{(6-\kappa)n}\rceil,\qquad
 \delta_n=Ae^{-\kappa n}/N_n .
\]
The same two bounds on \(\delta_n\) in \eqref{axc:sizes} hold and
\(\sum_n N_n\delta_ne^{3n/p}<\infty\). The local argument at \(p=12\)
still applies. The single-packet estimates are unchanged, including
\eqref{axc:gain}. In the block sums \eqref{axc:BU} and
\eqref{axc:block}, \(e^{n/2}\) becomes \(e^{\nu n}\).
Specifically, take
\[
 C_U=\frac{C_0}{1-e^{-\nu}},\qquad
 T_d=\frac{1}{c_*A(1-e^{-\nu})}<1,\qquad
 S=2+\frac{C_Ue^{-\nu}}{c_*(1-e^{-\nu})}
\]
before choosing \(K_0,\eta_n,B\) and the radii as above.
Lemma~\ref{axc:wait} applies with
\(w_n=(c_*A)^{-1}e^{-\nu n}\), and
\(C_U A e^{\nu n}\sum_{k>n}w_k=S-2\). This proves the same
uniform vorticity bound and finite lifespan for the modified datum.
The choice of \(\kappa\) may depend on \(p\). No conclusion for \(p\le3\)
is drawn from this variation.

\begin{remark}[The axisymmetric Lorentz condition]
There is a separate global result for axisymmetric flows without swirl
in critical Besov spaces under the additional hypothesis
\(\Omega_0^\theta/r\in L^{3,1}(\mathbb R^3)\)
\cite[Theorem 1.1]{axc:AHK}. Here, writing \(q_{\rm abs}=|\Omega_0^\theta|/r\),
disjointness and cylindrical integration for the original weights give
\[
 \|q_{\rm abs}\|_3^3
 \lesssim\sum_{n\ge0}N_n\delta_n^3\varepsilon_n^{-1}
 =A\sum_{n\ge0}e^{5n/2}\delta_n^2<\infty .
\]
On a fixed subrectangle where \(f\) is bounded below, the lifted packet
contains a set of volume \(v_i=c_f R_i^3\varepsilon_n^2\) on which
\(q_{\rm abs}\ge c\delta_n/(R_i\varepsilon_n)\).
The intervals \([v_i/2,v_i]\) are disjoint by \eqref{axc:radii}. Integrating
the decreasing rearrangement \(q_{\rm abs}^*\) over these intervals gives
\[
 \int_0^\infty s^{1/3}q_{\rm abs}^*(s)\,\frac{ds}{s}
 \gtrsim \sum_n N_n\delta_n\varepsilon_n^{-1/3}
 = A\sum_n e^{n/2}=\infty .
\]
Thus \(\Omega_0^\theta/r\in L^3\setminus L^{3,1}\). The extra Lorentz
hypothesis fails even though the ordinary vorticity stays bounded all
the way to \(T_*\).
\end{remark}

\medskip

\paragraph{AI Use Disclosure.} The author started this research project several years ago. During its final stage, ChatGPT was used as an auxiliary tool to assist with mathematical discussions, checking arguments, language editing, and improving the clarity and presentation of the manuscript. The author takes full responsibility for the mathematical results, arguments, and conclusions presented in this paper.



\end{document}